\documentclass[11pt]{article}

\usepackage[margin=1in]{geometry}
\usepackage{amsmath,amssymb,amsthm}
\usepackage{microtype}
\usepackage{xcolor}
\usepackage{graphicx}
\usepackage{float}
\usepackage{pgfplots}
\usepackage{comment}
\pgfplotsset{compat=1.18}
\usetikzlibrary{arrows.meta}
\usepackage[pdfusetitle,colorlinks=true,linkcolor=blue!55!black,
  citecolor=blue!55!black,urlcolor=blue!55!black]{hyperref}

\theoremstyle{plain}
\newtheorem{theorem}{Theorem}[section]
\newtheorem{lemma}[theorem]{Lemma}
\newtheorem{proposition}[theorem]{Proposition}

\theoremstyle{definition}
\newtheorem{definition}[theorem]{Definition}

\newcommand{\ex}{\operatorname{ex}}
\allowdisplaybreaks[1]
\title{Improved upper bounds for $C_4$-free graphs}
\author{Tianchi Yang\footnote{School of Mathematics, Georgia Institute of Technology, Atlanta, GA, USA}~~~~ Xingxing Yu \footnote{School of Mathematics, Georgia Institute of Technology, Atlanta, GA, USA. Partially supported by NSF grant DMS-2348702.}}
\date{}

\begin{document}
\maketitle

\begin{abstract}
The study on the extremal problem for the $4$-cycle dates back
to Erd\H{o}s's work in 1938.
We establish improved upper bounds for $\ex(n,C_4)$. Our approach combines weighted quasirandomness estimates
with degree-deficiency arguments. These new bounds are tight up to $O(n^{31/32})$ when $n=q^2-q+1+c$, $3q/2\le c\le 2q$, and $q$ is a prime power. We also observe that if certain
combinatorial designs exist then these new bounds are tight up to $O(n^{31/32})$ for  large $n$.

\end{abstract}



\section{Introduction}
For a graph $F$, we use $ex(n, F)$ to denote the Tur\'{a}n number of $F$, the maximal number of edges in an $n$-vertex graph with no subgraph isomorphic to $F$. Determining $ex(n, C_4)$, where $C_4$ is the $4$-cycle  dates back to Erd\H{o}s's 1938 work on
multiplicative properties of integer sequences \cite{Er38,FS13}.  The classical K\H{o}v\'ari--S\'os--Tur\'an--Reiman
bound \cite{KST,R58} states that
\begin{equation}\label{eq:reiman}
 \ex(n,C_4)\le \frac n4\bigl(1+\sqrt{4n-3}\bigr)
 =\frac12n^{3/2}+\frac14n+O(\sqrt n).
\end{equation}
For every prime power $q$, the polarity constructions of Brown and
of Erd\H{o}s--R\'enyi--S\'os \cite{Br66,ERS} give
$\ex(q^2+q+1,C_4)\ge \frac12q(q+1)^2=\frac 12 n^{3/2}+\frac 14 n-O(\sqrt{n})$.
F\"uredi proved the matching upper bound for all sufficiently large $q$
\cite{Fur83,Fur96};  thus \eqref{eq:reiman} is sharp up to $O(\sqrt n)$ when $n=q^2+q+1$ and $q$ is a prime power.

Erd\H{o}s conjectured in the 1970s \cite{Er76} that
$\ex(n,C_4)=\frac12n^{3/2}+\frac14n+o(n)$.
Ma and Yang \cite{MY23} disproved this conjecture by showing that,
for some absolute constant $\delta>0$,
$\ex(n,C_4)\le\frac12n^{3/2}+(\frac14-\delta)n$
on a set of integers $n$ of positive density. In this paper, we improve the classical bound on $ex(n,C_4)$ by writing $n$ in the form of $q^2-q+1+c$ with $0\le c\le 2q$ and considering three ranges of $c$. 

\begin{theorem}\label{thm:main}
For all sufficiently large positive integers $q$ and all integers
$0\le c\le2q$, let $n=q^2-q+1+c$.  Then
\[
 \ex(n,C_4)\le \frac{nq}{2}+
 \begin{cases}
  0,&0\le c\le q/2-q^{0.9},\\[1mm]
  \dfrac{(2c-q)^2}{16}+2q^{31/16},&q/2-q^{0.9}<c\le3q/2,\\[2mm]
  \dfrac{cq}{2} -\dfrac{q^2}{2}+2q^{31/16},&3q/2<c\le2q
 \end{cases}
 .
\]
\end{theorem}
{\bf Remark 1}.  $q^{0.9}$ can be replaced $q^{\varepsilon}$ for any positive $\varepsilon<1$ by making $q$ sufficiently large. 

{\bf Remark 2}. The bound is tight when $q$ is a prime power and $3q/2<c\le 2q$, since the orthogonal polarity of
$\mathrm{PG}(2,q)$ exists for every prime power $q$, see \cite{Br66,ERS}. In the final section we will also see that the bounds for $0\le c\le 3q/2$ are tight provided that certain designs exist. 

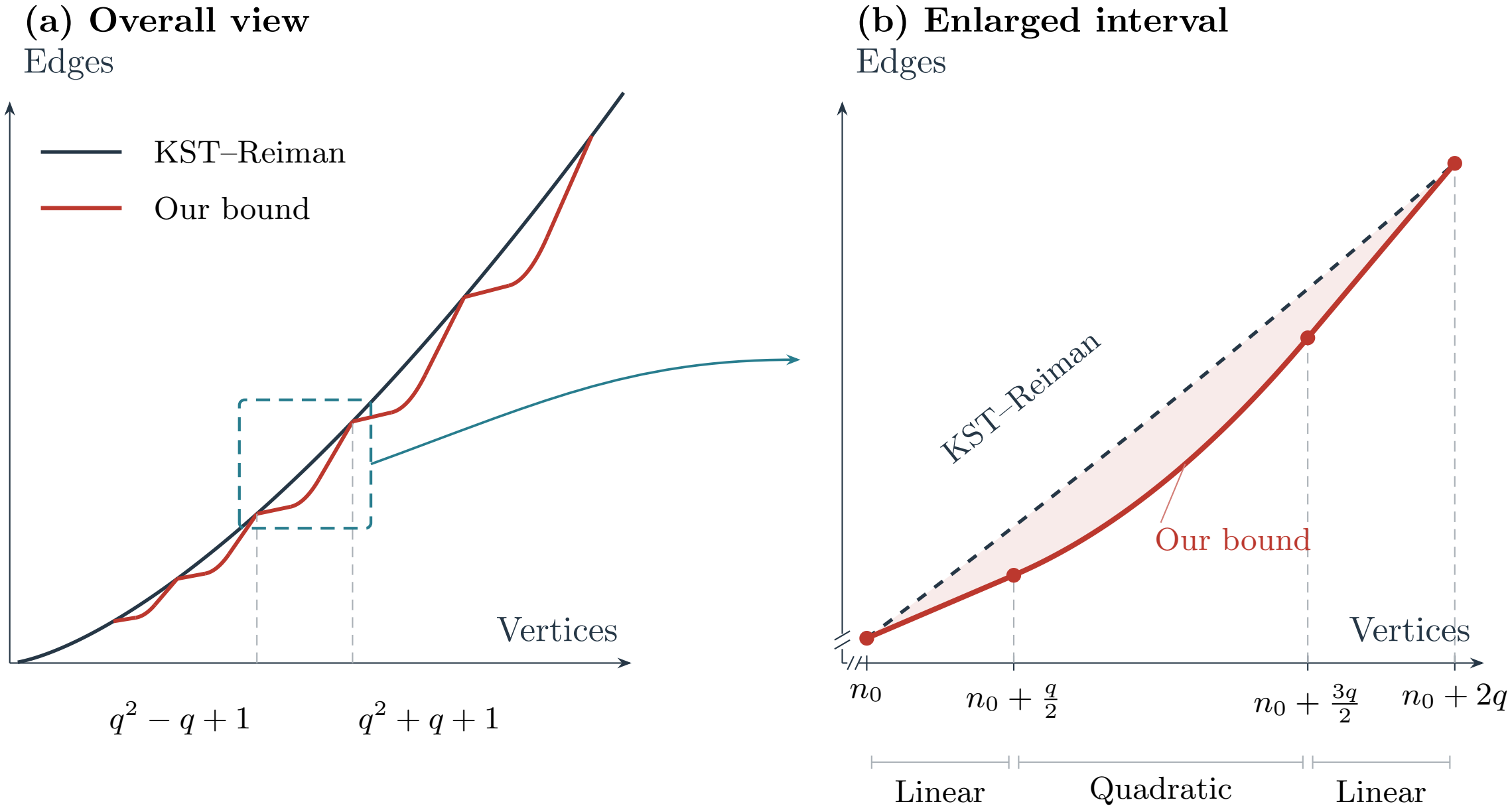
\begin{figure}[H]
 \centering
\begin{tikzpicture}
 \definecolor{profileRed}{HTML}{BC382E}
 \definecolor{referenceInk}{HTML}{263746}
 \definecolor{guideGray}{HTML}{AAB1B7}
 \definecolor{zoomTeal}{HTML}{287D8E}
 \pgfplotsset{profile axis/.style={
   scale only axis,width=6.2cm,height=5.6cm,
   axis lines=left,axis line style={referenceInk,thin,-{Stealth[length=4pt]}},
   tick style={referenceInk,thin},tick label style={font=\footnotesize},
   font=\small,clip=false,enlargelimits=false,
   every axis plot/.append style={line join=round},
 }}
 \begin{axis}[profile axis,name=overview,
   xmin=0,xmax=78,ymin=0,ymax=350,xtick=\empty,ytick=\empty]
  \addplot[referenceInk,line width=1pt,domain=1:77,samples=180]
    {x*(1+sqrt(4*x-3))/4};
  \pgfplotsinvokeforeach{4,5,6,7,8}{
   \addplot[profileRed,line width=1.1pt,domain=0:.7,samples=2]
    ({#1*#1-#1+1+#1*x},
     {(#1*#1-#1+1)*#1/2+(3*#1*#1+#1+1)*x/4-.625*#1*#1*x});
   \addplot[profileRed,line width=1.1pt,domain=.7:1.3,samples=60]
    ({#1*#1-#1+1+#1*x},
     {(#1*#1-#1+1)*#1/2+(3*#1*#1+#1+1)*x/4
      -.625*#1*#1*(.7+(x-.7)*(1.3-x)/.6)});
   \addplot[profileRed,line width=1.1pt,domain=1.3:2,samples=2]
    ({#1*#1-#1+1+#1*x},
     {(#1*#1-#1+1)*#1/2+(3*#1*#1+#1+1)*x/4-.625*#1*#1*(2-x)});
  }
  \node[anchor=west,font=\small\bfseries] at (rel axis cs:0,1.14)
    {(a) Overall view};
  \node[anchor=south west,text=referenceInk] at (rel axis cs:0,1.015) {Edges};
  \node[anchor=south east,text=referenceInk] at (rel axis cs:1,.015) {Vertices};
  \draw[referenceInk,line width=1pt]
    (rel axis cs:.05,.91)--(rel axis cs:.18,.91);
  \node[anchor=west,font=\footnotesize] at (rel axis cs:.21,.91) {KST--Reiman};
  \draw[profileRed,line width=1.2pt]
    (rel axis cs:.05,.81)--(rel axis cs:.18,.81);
  \node[anchor=west,font=\footnotesize] at (rel axis cs:.21,.81) {Our bound};
  \draw[guideGray,densely dashed,thin] (axis cs:31,0)--(axis cs:31,93);
  \draw[guideGray,densely dashed,thin] (axis cs:43,0)--(axis cs:43,150.5);
  \node[anchor=north east,yshift=-7pt,font=\footnotesize]
    at (axis cs:32,0) {$q^2-q+1$};
  \node[anchor=north west,yshift=-7pt,font=\footnotesize]
    at (axis cs:42,0) {$q^2+q+1$};
  \draw[zoomTeal,line width=.8pt,dash pattern=on 4pt off 2.5pt,
    rounded corners=1.5pt]
    (axis cs:28.8,84) rectangle (axis cs:45.3,164);
  \coordinate (zoom start) at (axis cs:45.3,124);
 \end{axis}

 \begin{axis}[profile axis,name=local,width=6.4cm,
   at={(overview.south west)},anchor=south west,xshift=8.3cm,
   xmin=30.5,xmax=43.6,ymin=90,ymax=158,
   xtick={31,34,40,43},
   xticklabels={$n_0$,$n_0+\frac q2$,$n_0+\frac{3q}{2}$,$n_0+2q$},
   ytick=\empty]
  \path[fill=profileRed!10,draw=none]
    plot[domain=31:43,samples=65]
      (axis cs:\x,{\x*(1+sqrt(4*\x-3))/4})
    -- plot[domain=43:40,samples=2]
      (axis cs:\x,{3*\x+1.5*(3*\x-111)-11*(\x-31)/24})
    -- plot[domain=40:34,samples=50]
      (axis cs:\x,{3*\x+1.5*(\x-34)^2/4-11*(\x-31)/24})
    -- (axis cs:31,93) -- cycle;
  \draw[guideGray,densely dashed,thin] (axis cs:34,90)--(axis cs:34,100.625);
  \draw[guideGray,densely dashed,thin] (axis cs:40,90)--(axis cs:40,129.375);
  \draw[guideGray,densely dashed,thin] (axis cs:43,90)--(axis cs:43,150.5);
  \addplot[referenceInk,line width=1pt,dashed,domain=31:43,samples=80]
    {x*(1+sqrt(4*x-3))/4};
  \addplot[profileRed,line width=1.5pt,domain=31:34,samples=2] {3*x-11*(x-31)/24};
  \addplot[profileRed,line width=1.5pt,domain=34:40,samples=65]
    {3*x+1.5*(x-34)^2/4-11*(x-31)/24};
  \addplot[profileRed,line width=1.5pt,domain=40:43,samples=2]
    {3*x+1.5*(3*x-111)-11*(x-31)/24};
  \addplot[profileRed,only marks,mark=*,mark size=1.9pt]
    coordinates {(31,93) (34,100.625) (40,129.375) (43,150.5)};
  \node[anchor=west,font=\small\bfseries] at (rel axis cs:0,1.14)
    {(b) Enlarged interval};
  \node[anchor=south west,text=referenceInk] at (rel axis cs:0,1.015) {Edges};
  \node[anchor=south east,text=referenceInk] at (rel axis cs:1,.015) {Vertices};
  \node[anchor=west,rotate=39,font=\footnotesize,text=referenceInk]
    at (axis cs:32.4,114) {KST--Reiman};
  \node[profileRed,anchor=west,font=\footnotesize]
    at (axis cs:36.6,105) {Our bound};
  \draw[profileRed!65,thin] (axis cs:37,107)--(axis cs:37.5,114.114583);
  \draw[guideGray,thin] (axis cs:31.1,78)--(axis cs:33.9,78)
    (axis cs:34.1,78)--(axis cs:39.9,78)
    (axis cs:40.1,78)--(axis cs:42.9,78);
  \pgfplotsinvokeforeach{31.1,33.9,34.1,39.9,40.1,42.9}{
    \draw[guideGray,thin] (axis cs:#1,77.2)--(axis cs:#1,78.8);
  }
  \node[font=\footnotesize] at (axis cs:32.5,74.5) {Linear};
  \node[font=\footnotesize] at (axis cs:37,74.5) {Quadratic};
  \node[font=\footnotesize] at (axis cs:41.5,74.5) {Linear};
  \draw[white,line width=3pt] (rel axis cs:0,.025)--(rel axis cs:0,.052);
  \draw[referenceInk,thin]
    (rel axis cs:-.012,.025)--(rel axis cs:.012,.041)
    (rel axis cs:-.012,.041)--(rel axis cs:.012,.057);
  \draw[white,line width=3pt] (rel axis cs:.008,0)--(rel axis cs:.026,0);
  \draw[referenceInk,thin]
    (rel axis cs:.008,-.012)--(rel axis cs:.018,.012)
    (rel axis cs:.020,-.012)--(rel axis cs:.030,.012);
  \coordinate (zoom end) at (rel axis cs:-.065,.54);
 \end{axis}
 \draw[zoomTeal,line width=.7pt,-{Stealth[length=4pt]}]
   (zoom start) to[out=20,in=180] (zoom end);
 \pgfresetboundingbox
 \path[use as bounding box]
   ([xshift=-.35cm,yshift=-1.65cm]overview.south west)
   rectangle ([xshift=.55cm,yshift=1cm]local.north east);
\end{tikzpicture}
 \caption{Comparison of the bounds in Theorem~\ref{thm:main} with the bound in \eqref{eq:reiman}:
 (a) overall view; (b) view of an enlarged interval, where $n_0=q^2-q+1$.
 Error terms are omitted and vertical separations are enlarged for
 visibility; transition points in (a) are not drawn to scale.}
 \label{fig:upper-bound-profile}
\end{figure}

{\bf Remark 3}. We now compare the bounds in Theorem~\ref{thm:main} with the bound in \eqref{eq:reiman}. Substituting $n=q^2-q+1+c$ into the right-hand side
of \eqref{eq:reiman} gives $\frac{nq}{2}+\frac{cq}{4}+O(q)$
for $0\le c\le2q$.
For fixed $q$, this main term is linear in $c$, whereas that in Theorem~\ref{thm:main} has a
linear--quadratic--linear form.
Figure~\ref{fig:upper-bound-profile} illustrates the comparison.

To derive the bounds in Theorem~\ref{thm:main}, we will compare $e(n,C_4)$ with $qn/2$. 
Observe that for any $n$-vertex graph $G$ and a positive integer $q$, we have $2e(G)-qn=\sum_{v\in V(G)}(d(v)-q)$, where $d(v)$ denotes the degree of $v$ in $G$. Thus, it is natural to define, for each vertex $v\in V(G)$, $q-d(v)$ as its {\it degree deficiency}, and $d(v)-q$ as its {\it degree surplus}.
Our proof obtains the piecewise bounds through degree-deficiency
estimates and weighted form of quasirandomness (see Lemmas~\ref{lem:high-high-subcritical} and \ref{lem:g(v)bounds}). Related approaches appear in
\cite{FKNW13,HMY21,MY23}.

Here a weighted form of quasirandomness means the following. For
$A,B\subseteq V(G)$, not necessarily disjoint, let
$e(A,B)=\sum_{b\in B}|N(b)\cap A|$ be the number of pairs
$(a,b)\in A\times B$ with $ab\in E(G)$. The usual form of quasirandomness
with edge density $1/q$ (see \cite{CGW89,CG02}) says that
\[
 \left|e(A,B)-\frac{|A||B|}{q}\right|=o(n^2/q)
 \qquad\text{for all } A,B\subseteq V(G).
\]
Now give each vertex $a\in A$ its degree surplus $s(a)=d(a)-q$ as a weight,
and let each such pair $(a,b)$ inherit the weight $s(a)$. Write
$s(X)=\sum_{x\in X}s(x)$ for $X\subseteq V(G)$. Then the total weight of
these pairs is $\sum_{b\in B}s(N(b)\cap A)$, and the weighted form is
\[
 \left|\sum_{b\in B}s(N(b)\cap A)-\frac{|B|}{q}s(A)\right|=o(n^2/q).
\]
If all weights are replaced by $1$, this is the usual form. We prove
estimates of this type for particular sets $A$ and $B$ in
Lemmas~\ref{lem:high-high-subcritical}(ii) and~\ref{lem:g(v)bounds}(ii),
where the latter uses a variant of the weight $s$.

 We organize the remainder of the paper as follows. In Section 2, we will prove some bounds on total deficiency and surplus for certain subsets of vertices. In Section 3, we will consider a set of vertices of large degree deficiency, denoted by $L_0$, relative surplus $g(v)=d(v)-q-d_{L_0}(v)$ for $v\in V(G)\setminus L_0$, and total deficiency $w_0(v)=\sum_{x\in N(v)\cap L_0}(q-d(x))$ of neighbors of $v$ in $L_0$ when $v$ has  positive surplus.  We will derive a lower bound on $W_0=\sum_{d(v)>q}w_0(v)$. In Section 4, we will prove an upper bound on $W_0$. In Section 5, we complete the proof of Theorem~\ref{thm:main}. In Section 6, we discuss a refinement of Theorem~\ref{thm:main} under a minimum degree restriction which is related to that star--$C_4$ Ramsey numbers.
In Section 7, we discuss certain combinatorial designs whose existence has implications on tightness of the bounds in Theorem~\ref{thm:main}.

\section{Degree deficiencies and weighted degrees}\label{sec:lemmas}

In this section, we prove several lemmas for bounding total deficiency and surplus of a vertex set in $C_4$-free graphs.  For a graph $G$ and $A\subseteq V(G)$, write $d_A(v)=|N(v)\cap A|$ and let $G[A]$ be the subgraph induced by $A$.

\begin{lemma}\label{lem:H-incidence}
    Let $G$ be a $C_4$-free graph of order $n$, $q$ be a positive integer, and $s(v)=d(v)-q$ for $v\in V(G)$.
    Then for any $H\subseteq V(G)$, 
\begin{itemize}

\item [(i)] $\sum_{v\in V(G)}d_H(v)^2
 \le |H|^2+\sum_{v\in V(G)}d_H(v)$, and 
 \item [(ii)]   $\sum_{v\in V(G)}d_H(v)= q|H|+ \sum_{v\in H}s(v)\le n+\sqrt n|H|$.
    \end{itemize}
\end{lemma}
\begin{proof}
Since $G$ is $C_4$-free, each pair of vertices in $H$ has at most one
common neighbor; so $
 \sum_{v\in V(G)}\binom{d_H(v)}{2}
 \le \binom{|H|}{2}.$ This gives (i). 
Thus, by Cauchy--Schwarz and by (i),
\[
 \left(\sum_{v\in V(G)}d_H(v)\right)^2
 \le n\sum_{v\in V(G)}d_H(v)^2 \le n\left(|H|^2+ \sum_{v\in V(G)}d_H(v)\right).
\]
Counting the edges incident with vertices in $H$ gives $\sum_{v\in V(G)}d_H(v)=\sum_{v\in H}d(v)$. For convenience,  write $s(H)=\sum_{v\in H}s(v)$. Then
$\sum_{v\in V(G)}d_H(v) =\sum_{v\in H}d(v)=q|H|+s(H)$.
Combining this with the above inequality,  we obtain
\[
 \bigl(q|H|+s(H)\bigr)^2
 -n\bigl(q|H|+s(H)\bigr)
 -n|H|^2\le0.
\]
Solving for $q|H|+s(H)$, we have
\[
 q|H|+s(H)
 \le\frac{n+\sqrt{n^2+4n|H|^2}}{2}
 \le \frac{n+n +2\sqrt n|H|}{2}
 =n+\sqrt n|H|,
\]
complete the proof.
\end{proof}

For the remainder of this section, we let $G$ be a $C_4$-free graph  of order $n=q^2-q+1+c$, where $q$ is a positive integer and $0\le c\le 2q$. 
For each vertex $v\in V(G)$, write $f(v)=q-d(v)$  and $s(v)=d(v)-q$; and for $A\subseteq V(G)$, let $f(A)=\sum_{v\in A}f(v)$ and $s(A)=\sum_{v\in A}s(v)$. 
Note that $f(A)=-s(A)$, and $f(v)=s(v)=0$ when $d(v)=q$. 
We will consider the set of vertices of $G$ with positive deficiency, denoted by
\[
 L=\{v\in V(G):d(v)\le q-1\}=\{v\in V(G): f(v)>0\},
\] 
and the set of vertices of $G$ with positive surplus, denoted by
\[
 H=\{u\in V(G):d(u)\ge q+1\}=\{v\in V(G):s(u)>0\}.
\]

Note that $2e(G)-qn=s(H)-f(L)$. Thus, to bound $e(G)-qn/2$, we  bound $f(L)$ and $s(H)$. For each $u\in H$,
\[
 w(u)=\sum_{v\in N(u)\cap L}f(v)=f(N(u)\cap L), 
\]
and we will bound $\sum_{u\in H} w(u)$ and $\sum_{u\in H}w(u)^2$. We start with a lower bound on $w(u)$.

\begin{lemma}\label{lem:local-deficiency}
 For every $u\in H$,
$ w(u)
 \ge (q-1)s(u)-c+s(N(u)\cap H).$
\end{lemma}

\begin{proof}
Fix $u\in H$. By the definitions of $f,s, L,H$, we have
\[
 \sum_{v\in N(u)}(q-d(v))=\sum_{v\in N(u)\cap L}f(v)-\sum_{v\in N(u)\cap H}s(v)
 =w(u)-s(N(u)\cap H).
\]
Hence, $w(u)=\sum_{v\in N(u)}(q-d(v))+s(N(u)\cap H)$. 
It suffices to show  
\[
\sum_{v\in N(u)}(q-d(v))\ge (q-1)s(u)-c.
\] 

Note that   $\sum_{v\in N(u)}(q-d(v))=(q-1)d(u)-\sum_{v\in N(u)}(d(v)-1)$.  Since for distinct $v,w\in N(u)$, 
$N(v)\setminus\{u\}$ and $N(w)\setminus\{u\}$ are disjoint (as $G$ is $C_4$-free), we have
\[
 \sum_{v\in N(u)}(d(v)-1)
 =\sum_{v\in N(u)}|N(v)\setminus\{u\}|
 =\left|\bigcup_{v\in N(u)}(N(v)\setminus\{u\})\right|
 \le n-1.
\]
Hence, 
\[
 \sum_{v\in N(u)}(q-d(v))
 \ge(q-1)d(u)-n+1= (q-1)s(u)-c,
\]
as $d(u)=q+s(u)$ and $n=q^2-q+1+c$. 
\end{proof}

Next, we bound $\sum_{u\in H}w(u)^2$. 

\begin{lemma}\label{lem:weighted-square}
$ \sum_{u\in H}w(u)^2
 \le f(L)^2+\frac{q^2}{4}f(L).
$
\end{lemma}

\begin{proof}
First, note that 
\begin{align*}
 \quad \sum_{u\in H}w(u)^2
 &=\sum_{u\in H}
   \left(\sum_{v\in N(u)\cap L}f(v)\right)^2 \\
 &=\sum_{u\in H}\sum_{v\in N(u)\cap L}f(v)^2
   +2\sum_{u\in H}
      \sum_{\{v,z\}\subseteq N(u)\cap L}f(v)f(z)\\
 &=\sum_{v\in L}f(v)^2d_H(v)
   +2\sum_{\{v,z\}\subseteq L}
       f(v)f(z)|N(v)\cap N(z)\cap H|.
\end{align*}
 
For each $v\in L$, we have 
$d_H(v)\le d(v)=q-f(v)$, and $f(v)(q-f(v))\le q^2/4$ as $0\le f(v)\le q$. 
Hence, 
\[
 \sum_{v\in L}f(v)^2d_H(v)
 \le\sum_{v\in L}f(v)^2(q-f(v))
 \le\frac{q^2}{4}\sum_{v\in L}f(v)
 =\frac{q^2}{4}f(L).
\]
Since $G$ is $C_4$-free, $|N(v)\cap N(z)\cap H|\le 1$ for distinct $v,z\in L$.  Hence, 
\[
 2\sum_{\{v,z\}\subseteq L}
 f(v)f(z)|N(v)\cap N(z)\cap H|
 \le2\sum_{\{v,z\}\subseteq L}f(v)f(z)
 \le
 \left(\sum_{v\in L}f(v)\right)
 \left(\sum_{z\in L}f(z)\right)
 =f(L)^2.
\]

Therefore,  $\sum_{u\in H}w(u)^2
 \le f(L)^2+\frac{q^2}{4}f(L)$, as desired.
\end{proof}

We now use the above lemmas to provide bounds on $s(H)$ and $s(N(u)\cap H)$ when $c\le q/2-q^{0.9}$. Note that the terms $q^{0.9}$ and $q^{1.9}/2$ in the lemma below may be replaced by $q^{1-\varepsilon}$ and $q^{2-\varepsilon}/2$ for sufficiently large $q$.

\begin{lemma}\label{lem:high-high-subcritical}
Suppose $c\le q/2-q^{0.9}$ and $f(L)< s(H)$. Then for sufficiently large $q$, 
\begin{itemize}
 \item [(i)] $q^{1.9}/2<|H|\le s(H)<q^2$, and
\item [(ii)] $\sum_{u\in H}s(N(u)\cap H)
 =\frac{|H|s(H)}q+O(q^{5/2})$. 
 \end{itemize}
\end{lemma}

\begin{proof} Note $s(H)\ge|H|$ as $H\ne \emptyset$ by the assumption $f(L)<s(H)$. We now show $|H|>q^{1.9}/2$. 
For $u\in H$, Lemma~\ref{lem:local-deficiency} and $s(u)\ge1$ imply
$w(u)\ge(q-1)s(u)-c\ge(q-1-c)s(u)$. Hence, 
\[\sum_{u\in H}w(u)^2\ge (q-1-c)^2\sum_{u\in H}s(u)^2\ge (q-1-c)^2\frac{s(H)^2}{|H|}, 
\]
where the second inequality follows from Cauchy-Schwarz. On the other hand, by Lemma~\ref{lem:weighted-square}, and the assumption $f(L)<s(H)$, 
 \[\sum_{u\in H}w(u)^2<s(H)^2+ \frac{q^2}{4}s(H).
\]
Thus 
\[
 (q-1-c)^2<|H|+\frac{q^2|H|}{4s(H)}\le |H|+\frac{q^2}{4}. 
\]
Therefore, since $c\le q/2-q^{0.9}$, 
\[
 |H|> (q-1-c)^2-\frac{q^2}{4}\ge 
 \left(\frac q2+q^{0.9}-1\right)^2-\frac{q^2}{4}
 >\frac12q^{1.9},
\]
when $q$ is large. 
 By Lemma~\ref{lem:H-incidence}, $q|H|+s(H)\le n+\sqrt{n}|H|$. Since $c\le q/2-q^{0.9}$, we have $q-1-c\ge q/3$ and $n<q^2$ for all sufficiently
large $q$.  Therefore,
 $s(H)\le n-|H|(q-\sqrt n)\le n<q^2$, completing the proof of (i).

To prove (ii), we note that $ \sum_{u\in H}s(N(u)\cap H)=\sum_{u\in H}\sum_{v\in N(u)\cap H}s(v)=\sum_{v\in H}s(v)d_H(v)$. Hence, 
\begin{align*}
 \sum_{u\in H}s(N(u)\cap H)-\frac{|H|s(H)}q
 =\sum_{v\in H}s(v)d_H(v)-\frac{|H|s(H)}q
 =\sum_{v\in H}s(v)\left(d_H(v)-\frac{|H|}{q}\right).
\end{align*}
By Cauchy--Schwarz,
\[
 \left|\sum_{v\in H}s(v)\left(d_H(v)-\frac{|H|}{q}\right)\right|
 \le
 \left(\sum_{v\in H}s(v)^2\right)^{1/2}
 \left(\sum_{v\in H}\left(d_H(v)-\frac{|H|}{q}\right)^2\right)^{1/2}.
\]

Since $(q-1-c)s(u)\le w(u)$ and $q-1-c>q/3$ for large $q$, we have $s(u)\le \frac 3q w(u)$. Hence, since $s(H)<q^2$, 
 \[ \sum_{v\in H}s(v)^2
 \le\frac9{q^2}\sum_{v\in H}w(v)^2
 <\frac9{q^2}\left(s(H)^2+\frac{q^2}{4}s(H)\right)
 <\frac{45}{4}q^2=O(q^2).
\]
By Lemma~\ref{lem:H-incidence}, $\sum_{v\in V(G)}d_H(v)^2 \le |H|^2+q|H|+s(H)$.  Since $n<q^2$  and $0<|H|\le s(H)<q^2$, $q|H|+s(H) =O(q^3)$. Hence
\begin{align*}
 \sum_{v\in H}\left(d_H(v)-\frac{|H|}{q}\right)^2
 &\le\sum_{v\in V(G)}\left(d_H(v)-\frac{|H|}{q}\right)^2=\sum_{v\in V(G)}d_H(v)^2
   -\frac{2|H|}{q}\bigl(q|H|+s(H)\bigr)
   +\frac{n|H|^2}{q^2}\\
 &\le\left(\frac{n}{q^2}-1\right)|H|^2
   +q|H|+s(H)-\frac{2|H|s(H)}q\\
 &\le q|H|+s(H)=O(q^3).
\end{align*}
Now (ii) follows from the Cauchy-Schwarz inequality and the two bounds. 
\end{proof}

 We now bound $s(H)$ when $q/2\le c\le 3q/2$. 
\begin{lemma}\label{clm:degree-moments}
Suppose $c\le 3q/2$ and $2e(G)>qn$.  Then $f(L)<s(H)\le\frac54q^2+O(q)$ and
$s(H)+f(L)+\sum_{u\in H}s(u)^2=O(q^2)$, with an absolute implicit
constant. 
\end{lemma}

\begin{proof}
Note $H\ne\varnothing$ as $s(H)-f(L)=2e(G)-qn>0$.  Thus, by Lemma~\ref{lem:H-incidence}, $f(L)<s(H)\le n+|H|(\sqrt n-q)$.
Since $n\le q^2+q/2+1$, $\sqrt n-q=\frac {n-q^2}{\sqrt{n}+q}\le \frac {q/2+1}{2q}=1/4+O(1/q)$. Hence, since $|H|\le n\le q^2+q/2+1$, $f(L)<s(H)\le \frac54q^2+O(q)$.  

For $u\in H$, Lemma~\ref{lem:local-deficiency} gives
$w(u)\ge(q-1)s(u)-c$, while Lemma~\ref{lem:weighted-square} and the
bound on $f(L)$ give $\sum_{u\in H}w(u)^2=O(q^4)$.  When $s(u)\ge2$,
the assumption $c\le3q/2$ implies $w(u)\ge qs(u)/5$ for all
sufficiently large $q$.  Thus these vertices contribute $O(q^2)$ to
$\sum_{u\in H}s(u)^2$; those with $s(u)=1$ contribute at most
$|H|=O(q^2)$.  This proves the claim.
\end{proof}

\section{Vertices of large degree deficiency}

Let $q$ be a positive integer and $G$ be a $C_4$-free graph on $n=q^2-q+1+c$ vertices, where $0\le c\le 2q$. Recall the notation $L=\{v\in V(G):d(v)\le q-1\}=\{v\in V(G): f(v)>0\}$ and $H=\{u\in V(G):d(u)\ge q+1\}=\{v\in V(G):s(u)>0\}$. To deal with the range $q/2\le c\le 3q/2$, we will separate the vertices in $L$  of large deficiency by setting
\[
  L_0=\{x\in L:f(x)\ge q^{3/4}\} \mbox{ and } U=V(G)\setminus L_0.
  \]

\begin{lemma}\label{eq:L0-basic} 
Suppose $e(G)>qn/2$ and $c\le 3q/2$. Then 
    \begin{itemize}
       \item [(i)] $|L_0|\le\left(\frac54+o(1)\right)q^{5/4}$. 
       \item [(ii)] $e(G[L_0])\le\left(\frac{5\sqrt5}{16}+o(1)\right)q^{15/8}$.
       \item [(iii)] $\sum_{v\in U}d_{L_0}(v)^2\le |L_0|(|L_0|-1)+q|L_0|=O(q^{5/2})$.
    \end{itemize}
\end{lemma}

\begin{proof} 
By definition of $L_0$ and by Lemma~\ref{clm:degree-moments},
we have $q^{3/4}|L_0|\le f(L)\le(5/4)q^2+O(q)$, which implies (i). Since $G[L_0]$ is $C_4$-free, it follows from \eqref{eq:reiman} that $2e(G[L_0])\le |L_0|^{3/2}+O(|L_0|)$ which, combined with (i), gives (ii). Since $G$ is $C_4$-free, each pair of vertices in $L_0$ has at most one
common neighbor; so $
 \sum_{v\in V(G)}\binom{d_{L_0}(v)}{2}
 \le \binom{|L_0|}{2}.$ This gives
\[
\sum_{v\in V(G)}d_{L_0}(v)^2
 \le |L_0|^2-|L_0|+\sum_{v\in V(G)}d_{L_0}(v).
\]
Since $\sum_{v\in U}d_{L_0}(v)=\sum_{u\in L_0}d_U(u)\le q|L_0|$, we have (iii). 
\end{proof}

We will investigate
$g(v)=d_U(v)-q=d(v)-q-d_{L_0}(v)$  for $v\in U$. Write
$g(X)=\sum_{v\in X}g(v)$ for $X\subseteq U$.

\begin{lemma} \label{lem:g(v)bounds}
Suppose $e(G)>qn/2$ and $c\le 3q/2$. Then 
\begin{itemize}
 \item  [(i)] $\sum_{v\in U}g(v)^2\le\left(\frac 52+o(1)\right)q^{11/4}$, and 
 \item [(ii)] for each $Z\subseteq H$, $\left|
 \sum_{v\in Z}\sum_{u\in N(v)\cap U}g(u)
 -\frac{|Z|}{q}g(U)
 \right|\le\left(\frac{\sqrt{15}}2+o(1)\right)q^{23/8}$, where the $o(1)$ term is independent of $Z$.
\end{itemize}
\end{lemma}
\begin{proof}
Since $g(v)=d(v)-q-d_{L_0}(v)$ for $v\in U$,
\[
 \sum_{v\in U}g(v)^2
 \le 2\sum_{v\in U}(d(v)-q)^2
    +2\sum_{v\in U}d_{L_0}(v)^2= 2\sum_{v\in H}s(v)^2+2\sum_{v\in L\setminus L_0}f(v)^2
    +2\sum_{v\in U}d_{L_0}(v)^2.
\]
Now (i) follows, since  $\sum_{v\in H}s(v)^2=O(q^2)$ (by Lemma~\ref{clm:degree-moments}), $\sum_{v\in U}d_{L_0}(v)^2=O(q^{5/2})$ (by Lemma \ref{eq:L0-basic} (iii)), and   $\sum_{v\in L\setminus L_0}f(v)^2
 \le q^{3/4}f(L)\le\left(\frac54+o(1)\right)q^{11/4}$ (since   $0<f(v)<q^{3/4}$ for $v\in L\setminus L_0$, and $f(L)\le 5q^2/4+O(q)$ by Lemma~\ref{clm:degree-moments}). 

To prove (ii), we first note that 
\[
 \sum_{v\in Z}\sum_{u\in N(v)\cap U}g(u)-\frac{|Z|}{q}g(U)=\sum_{u\in U}d_Z(u)g(u) -\frac{|Z|}{q}\sum_{u\in U}g(u)
 =\sum_{u\in U}\left(d_Z(u)-\frac{|Z|}{q}\right)g(u).
\]
By Cauchy-Schwarz, 
\[ 
\left|\sum_{u\in U}\left(d_Z(u)-\frac{|Z|}{q}\right)g(u)\right|
 \le
 \left(\sum_{u\in U}\left(d_Z(u)-\frac{|Z|}{q}\right)^2\right)^{1/2}
 \left(\sum_{u\in U}g(u)^2\right)^{1/2}.
 \]
The second term in the right-hand side is bounded by $(\sqrt{5/2}+o(1))q^{11/8}$ by (i). To bound the first term of the right-hand side, we use 
$ \sum_{u\in V(G)}d_Z(u)=q|Z|+s(Z)$ and $\sum_{u\in V(G)}d_Z(u)^2
 \le |Z|^2+\sum_{u\in V(G)}d_Z(u)$, from Lemma~\ref{lem:H-incidence}. 
Consequently,
\begin{align*}
 \sum_{u\in V(G)}\left(d_Z(u)-\frac{|Z|}{q}\right)^2
 &=\sum_{u\in V(G)}d_Z(u)^2
   -\frac{2|Z|}{q}\bigl(q|Z|+s(Z)\bigr)
   +\frac{n|Z|^2}{q^2}\\
 &\le\left(\frac{n}{q^2}-1\right)|Z|^2
   +(q-1)|Z|+s(Z)-\frac{2|Z|s(Z)}q\\
   &\le \left(\frac{n}{q^2}-1\right)n^2
   +(q-1)n+s(Z) \quad \mbox{ (since $|Z|\le n$)}\\
 &\le\left(\frac32+o(1)\right)q^3, 
\end{align*}
since $n\le q^2+q/2+1$ and
$0\le s(Z)\le s(H)=O(q^2)$ (by Lemma~\ref{clm:degree-moments}). Now (ii) follows.     
\end{proof}

 For each $v\in H$, let $w_0(v)=\sum_{x\in N(v)\cap L_0}f(x)$ and 
 $W_0=\sum_{v\in H}w_0(v)$. Hence 
\[ W_0 =\sum_{x\in L_0}f(x)d_H(x).
\]
We will bound $W_0$ from below by the following lemma.

\begin{lemma}\label{lem:W-basic-lower} 
Suppose $e(G)>qn/2$ and $c\le 3q/2$. Then 
for all sufficiently large $q$ and for every $Z\subseteq H$, 
\[
 \sum_{v\in Z}w_0(v)\ge qs(Z)+|Z|(\omega-q)
 -\frac72q^{23/8}, 
\]
where  $\omega =q -c+|L_0|+g(U)/q$. 
\end{lemma}

\begin{proof}
Let $Z\subseteq H$.
Fix $v\in H$. 
Since $G$ is $C_4$-free, the sets $(N(y)\cap U)\setminus\{v\}$ for $y\in N(v)$
are pairwise disjoint.  Thus 
\[
|U|-1 \ge\sum_{y\in N(v)}(d_U(y)-1)=\sum_{y\in N(v)\cap U}(d_U(y)-1)+ \sum_{y\in N(v)\cap L_0}(d_U(y)-1).
\]
Since $d_U(y)=q+g(y)$ for $y\in U$ and
$d_U(y)=q-f(y)-d_{L_0}(y)$ for $y\in L_0$, we have 
\[
|U|-1 \ge (q-1)d(v)-w_0(v)+\sum_{u\in N(v)\cap U}g(u) 
   -\sum_{x\in N(v)\cap L_0}d_{L_0}(x).
\]
Therefore, since $d(v)=q+s(v)$ and
$|U|=q^2-q+1+c-|L_0|$, 
\begin{equation*}\label{eq:w0-local-lower}
 w_0(v)\ge(q-1)s(v)-c+|L_0|
 +\sum_{u\in N(v)\cap U}g(u)
 -\sum_{x\in N(v)\cap L_0}d_{L_0}(x).
\end{equation*}
Hence, 
\[
\sum_{v\in Z}w_0(v)\ge (q-1)s(Z)+|Z|(-c+|L_0|) +\sum_{v\in Z}\sum_{u\in N(v)\cap U}g(u)-\sum_{v\in Z}\sum_{x\in N(v)\cap L_0}d_{L_0}(x).
\]
By Lemma~\ref{lem:g(v)bounds}(ii), $\sum_{v\in Z}\sum_{u\in N(v)\cap U}g(u)\ge \frac{|Z|}q g(U)-(\frac{\sqrt{15}}2+o(1))q^{23/8}$. 
Double counting edges within $L_0$, we obtain
\[
 \sum_{v\in Z}\sum_{x\in N(v)\cap L_0}d_{L_0}(x)
 =\sum_{x\in L_0}d_{L_0}(x)d_Z(x)
\le q\sum_{x\in L_0}d_{L_0}(x)=2q e(G[L_0]),
\]
since $d_Z(x)\le d(x)\le q$ for $x\in L_0$.
Therefore,
\begin{align*}
 \sum_{v\in Z}w_0(v)\ge{}&(q-1)s(Z)
 +|Z|\left(-c+|L_0|+\frac{g(U)}q\right)
 -2q e(G[L_0])
 -\left(\frac{\sqrt{15}}2+o(1)\right)q^{23/8}\\
 \ge{}&q s(Z)+|Z|(\omega-q)
 -\frac72q^{23/8},
\end{align*}
where the last inequality holds since
$0\le s(Z)\le s(H)=O(q^2)=o(q^{23/8})$
by Lemma~\ref{clm:degree-moments},
$2q e(G[L_0])\le(5\sqrt5/8+o(1))q^{23/8}$ by Lemma~\ref{eq:L0-basic} (ii),
and $5\sqrt5/8+\sqrt{15}/2<7/2$.
\end{proof}

We now prove a lower bound for $W_0$, up to an
error term.

\begin{lemma}\label{lem:W-lower}
Suppose $e(G)>\frac{qn}{2}+\frac{(2c-q)^2}{16}+\frac74q^{31/16}$, $c\le3q/2$, and $\omega = q-c+|L_0|+g(U)/q$. 
For all sufficiently large $q$, 
\begin{itemize}
\item [(i)]  $\frac72q^{15/16}<\omega<q$, 
\item [(ii)] $q\omega =q(q-c)+(2e(G)-qn)+2f(L_0)+2e(G[L_0])$, and 
\item [(iii)]
$ W_0\ge\omega s(H)-\frac72q^{23/8}$.
In particular,
 $W_0\ge\omega\bigl(2e(G)-qn+f(L_0)\bigr)-\frac72q^{23/8}.$
\end{itemize}
\end{lemma}

\begin{proof}
First, we claim $\omega<q$. For,  suppose  $\omega\ge q$. Then by Lemma~\ref{lem:W-basic-lower}
with $Z=H$, we have 
$W_0\ge qs(H)-\frac 72 q^{23/8}$.  By definition, $
 W_0=\sum_{x\in L_0}f(x)d_H(x)\le q\sum_{x\in L_0}f(x)=qf(L_0)$. So $s(H)-f(L_0)\le \frac 72 q^{15/8}$. On the other hand, $s(H)-f(L_0)\ge s(H)-f(L)=2(e(G)-qn/2)>\frac72q^{31/16}$ (by assumption),
a contradiction since $31/16>15/8$.

Next, we claim that $|L_0|+\frac{g(U)}{q}\ge \frac{2e(G)-qn}{q}$.  Since
$d(u)-q=g(u)+d_{L_0}(u)$ for $u\in U$,
\[
 2e(G)-qn
 =\sum_{x\in L_0}(d(x)-q)+\sum_{u\in U}(d(u)-q)
 =-f(L_0)+g(U)+\sum_{u\in U}d_{L_0}(u).
\]
Since $\sum_{u\in U}d_{L_0}(u)$
 counts edges between $L_0$ and $U$, 
 \[\sum_{u\in U}d_{L_0}(u)
 =\sum_{x\in L_0}d_U(x)
 =\sum_{x\in L_0}\bigl(q-f(x)-d_{L_0}(x)\bigr)
 =q|L_0|-f(L_0)-2e(G[L_0]).
 \]
Therefore, 
\[
|L_0|+\frac{g(U)}q
 =\frac{2e(G)-qn+2f(L_0)+2e(G[L_0])}{q}.\]
This implies (ii) and  $|L_0|+\frac{g(U)}q
       \ge \frac{2e(G)-qn}{q}$ (
 since $f(L_0)$ and $e(G[L_0])$ are nonnegative). 

By the above claim and because $e(G)>\frac{qn}{2}+\frac{(2c-q)^2}{16}+\frac74q^{31/16}$, we have
\[
 \omega>q-c+\frac{(2c-q)^2}{8q}+\frac72q^{15/16}
 =\frac{(3q-2c)^2}{8q}+\frac72q^{15/16}\ge\frac72q^{15/16}.
\]
So (i) holds.  Since $\omega<q$ and $|H|\le s(H)$, it follows from Lemma~\ref{lem:W-basic-lower} that
\[
 W_0\ge qs(H)+(\omega-q)s(H)-\frac72q^{23/8}
 =\omega s(H)-\frac72q^{23/8}.
\]
Now (iii) holds, since
$ s(H)=2e(G)-qn+f(L)\ge2e(G)-qn+f(L_0)$. 
\end{proof}

\section{An upper bound for $W_0$}

Let $q$ be a sufficiently large integer and $G$ be a $C_4$-free graph on $n=q^2-q+1+c$ vertices, where $q/2\le c\le 3q/2$ and $e(G)>\frac{qn}{2}+\frac{(2c-q)^2}{16}+\frac74q^{31/16}$. Let $L,H,f,s, L_0,W_0$ be the same as in Section 3. Recall $\omega = q-c+|L_0|+g(U)/q$.  In this section, we prove an upper bound on $W_0$.
First, we need a bound on $f(L_0)$. 

\begin{lemma}\label{clm:B-total-deficiency}
Suppose $q/2\le c\le 3q/2$ and $e(G)>\frac{qn}{2}+\frac{(2c-q)^2}{16}+\frac74q^{31/16}$. Then \[f(L_0)< q\omega/2-(3q-2c)^2/16.\]
\end{lemma}

\begin{proof}
Since $e(G[L_0]))\ge 0$ and $e(G)>\frac{qn}{2}+\frac{(2c-q)^2}{16}+\frac74q^{31/16}$, it follows from Lemma~\ref{lem:W-lower} (ii) that 
\begin{align*}
f(L_0) &=q\omega/2-q(q-c)/2-(e(G)-qn/2)-e(G[L_0)])\\
&< q\omega/2 -q(q-c)/2 -(2c-q)^2/16-7q^{31/16}/4 \\
&=q\omega/2-(3q-2c)^2/16-7q^{31/16}/4\\
&<q\omega/2-(3q-2c)^2/16.
\end{align*}
\end{proof}

To derive a good upper bound on $W_0=\sum_{x\in L_0}f(x)d_H(x)$, we  write 
\[ 
W_0 =\sum_{x\in L_0}f(x)(1-\lambda_x)d_H(x)
   +\sum_{\substack{x\in L_0\\f(x)<\omega}}f(x)\lambda_x d_H(x), 
\]
where $ \lambda_x \in [0,1]$ and $\lambda_x=0$ when $f(x)\ge \omega$. For the first summation, we will use the bound $d_H(x)\le d(x)=q-f(x)$
for all $x\in L_0$. For the second summation, we use the following lemma.

\begin{lemma}\label{clm:cooperation-degree}
Let $\omega>0$ and  $H_\omega=\{v\in H:w_0(v)<\omega\}$. Then for every $x\in L_0$ with $f(x)<\omega$,
\[
 d_H(x)
 \le\sum_{z\in L_0}
       \frac{f(z)}{\max\{f(z),\omega-f(x)\}}
    +\frac{1}{\omega-f(x)}
      \sum_{v\in N(x)\cap H_\omega}(\omega-w_0(v)).
\]
\end{lemma}
\begin{proof}
Fix $x\in L_0$ with $f(x)<\omega$.  
If $v\in N(x)\cap H_\omega$ then, for every $z\in(N(v)\cap L_0)\setminus\{x\}$,
 $f(z)\le w_0(v)-f(x)<\omega-f(x)$; thus, 
\[
 \sum_{z\in(N(v)\cap L_0)\setminus\{x\}}
   \min\{f(z),\omega-f(x)\}=\sum_{z\in (N(v)\cap L_0)\setminus\{x\}}f(z)
 =w_0(v)-f(x)
 =\omega-f(x)-(\omega-w_0(v)).
\]
If $v\in N(x)\cap (H\setminus  H_\omega)$ then $w_0(v)\ge\omega$ and, hence,
\[
 \sum_{z\in(N(v)\cap L_0)\setminus\{x\}}
   \min\{f(z),\omega-f(x)\}\ge\omega-f(x); 
\]
as it is clear when $f(z)\ge \omega-f(x)$ for some $z\in (N(v)\cap L_0)\setminus \{x\}$, and otherwise it follows from $ \sum_{z\in(N(v)\cap L_0)\setminus\{x\}}f(z) =w_0(v)-f(x)$. 

Since $G$ is $C_4$-free, the sets
$(N(v)\cap L_0)\setminus\{x\}$, for $v\in N(x)\cap H$,
are pairwise disjoint. Therefore, 
\begin{align*}
(\omega-f(x))d_H(x)& \le \sum_{v\in N(x)\cap H}\sum_{z\in (N(v)\cap L_0)\setminus \{x\}} \min\{f(z),\omega-f(x)\}+\sum_{v\in N(x)\cap H_\omega}(\omega-w_0(v))\\
&\le\sum_{z\in L_0}\min\{f(z),\omega-f(x)\}
    +\sum_{v\in N(x)\cap H_\omega}(\omega-w_0(v)).
\end{align*}
Now the bound on $d_H(x)$ follows as $\omega-f(x)>0$ and
$\frac{\min\{f(z),\omega-f(x)\}}{\omega-f(x)}
=\frac{f(z)}{\max\{f(z),\omega-f(x)\}}$.
\end{proof}

To derive the desired upper bound for $W_0$, we choose $\lambda_x$ more carefully. Let $\omega>0$, and let \[
 \lambda(a)=
 \begin{cases}
  1,&a\le\omega/2,\\[1mm]
  \dfrac{\omega-a}{a},&\omega/2<a<\omega,\\[2mm]
  0,&a\ge\omega.
 \end{cases}
\]
For $x\in L_0$, write $\lambda_x=\lambda(f(x))$; thus $\lambda_x=0$
when $f(x)\ge\omega$. By Lemma~\ref{clm:cooperation-degree}, 
\begin{align}
 W_0
 &=\sum_{x\in L_0}f(x)(1-\lambda_x)d_H(x)
   +\sum_{\substack{x\in L_0\\f(x)<\omega}}f(x)\lambda_x d_H(x)\notag\\
 &\le\sum_{x\in L_0}f(x)(1-\lambda_x)(q-f(x))
   +\sum_{x,z\in L_0}
       \frac{f(x)f(z)\lambda_x}{\max\{f(z),\omega-f(x)\}}\notag\\
 &\quad+\sum_{\substack{x\in L_0\\f(x)<\omega}}
       \frac{f(x)\lambda_x}{\omega-f(x)}
       \sum_{v\in N(x)\cap H_\omega}(\omega-w_0(v)).
 \label{eq:capacity-split}
\end{align}

We will bound the right-hand side of (\ref{eq:capacity-split}) by first bounding the second and third terms, separately. The next lemma bounds the third term. 

\begin{lemma}\label{clm:shortfall-contribution}
\[
 \sum_{\substack{x\in L_0\\f(x)<\omega}}
 \frac{f(x)\lambda_x}{\omega-f(x)}
 \sum_{v\in N(x)\cap H_\omega}(\omega-w_0(v))
 \le7q^{23/8}.
\]
\end{lemma}

\begin{proof}
Reversing the order of summation, the left-hand side in the claim equals
\[
 \sum_{v\in H_\omega}(\omega-w_0(v))
 \sum_{\substack{x\in N(v)\cap L_0\\f(x)<\omega}}
 \frac{f(x)\lambda_x}{\omega-f(x)}.
\]
When $f(x)\le\omega/2$, 
$f(x)\lambda_x/(\omega-f(x))=f(x)/(\omega-f(x))$; when $\omega/2<f(x)<\omega$,  $f(x)\lambda_x/(\omega-f(x))=1$.  Thus  $f(x)\lambda_x/(\omega-f(x)) \le 2f(x)/\omega$.  Since
$\sum_{x\in N(v)\cap L_0}f(x)=w_0(v)<\omega$ for $v\in H_\omega$,
\[
 \sum_{\substack{x\in N(v)\cap L_0\\f(x)<\omega}}
 \frac{f(x)\lambda_x}{\omega-f(x)}
 \le\frac{2}{\omega}\sum_{x\in N(v)\cap L_0}f(x)
 =\frac{2w_0(v)}{\omega}<2.
\]
Consequently, \[
\sum_{\substack{x\in L_0\\f(x)<\omega}}
 \frac{f(x)\lambda_x}{\omega-f(x)}
 \sum_{v\in N(x)\cap H_\omega}(\omega-w_0(v)) \le 
2\sum_{v\in H_\omega}(\omega-w_0(v)).
\]

However, 
\begin{equation*}
\begin{aligned}
 \sum_{v\in H_\omega}(\omega-w_0(v))
 &=\omega|H_\omega|-\sum_{v\in H_\omega}w_0(v)\\
 &\le\omega|H_\omega|-qs(H_\omega)
      -(\omega-q)|H_\omega|+\frac72q^{23/8} \quad \mbox{(by Lemma~\ref{lem:W-basic-lower})} \\
 &=q\bigl(|H_\omega|-s(H_\omega)\bigr)+\frac72q^{23/8}\\
 &\le\frac72q^{23/8} \quad\mbox{(since $H_{\omega}\le s(H_{\omega})$)}.
\end{aligned}
\end{equation*}
This completes the proof of lemma. 
\end{proof}

For the second term in (\ref{eq:capacity-split}), we prove the following bound.

\begin{lemma}\label{eq:pair-weight-sum}
 \[\sum_{x,z\in L_0}
    \frac{f(x)f(z)\lambda_x}{\max\{f(z),\omega-f(x)\}}\le \frac{q\omega -(3q-2c)^2/8}{\omega}\sum_{x\in L_0}f(x)\lambda_x.
\]
\end{lemma}
\begin{proof}  Note the symmetry between $x$ and $z$ in the summation on the left hand side. By averaging, we have
\[ \sum_{x,z\in L_0}
    \frac{f(x)f(z)\lambda_x}{\max\{f(z),\omega-f(x)\}}\notag=\frac12\sum_{x,z\in L_0}f(x)f(z)
   \left(\frac{\lambda_x}{\max\{f(z),\omega-f(x)\}}
        +\frac{\lambda_z}{\max\{f(x),\omega-f(z)\}}\right).
\]

We claim that 
\begin{equation}\label{eq:pair-weight-bound} \frac{\lambda_x}{\max\{f(z),\omega-f(x)\}}
        +\frac{\lambda_z}{\max\{f(x),\omega-f(z)\}}
        \le \frac{ 2(\lambda_x+ \lambda_z) }{\omega}.
\end{equation}          
To prove \eqref{eq:pair-weight-bound}, we may assume
by symmetry that $f(x)\le f(z)$.  If $f(z)\ge\omega$, then
$\lambda_z=0$ and \eqref{eq:pair-weight-bound} is equivalent to
$ \frac{\lambda_x}{\max\{f(z),\omega-f(x)\}}
 \le\frac{2\lambda_x}{\omega}$, which holds since $f(z)\ge \omega$. 
If $f(z)\le\omega/2$ then $\lambda_x=\lambda_z=1$, 
$\max\{f(z),\omega-f(x)\}\ge \omega/2$, and $\max\{f(x),\omega-f(z)\}\ge \omega/2$; thus 
\eqref{eq:pair-weight-bound} holds. 
If  $f(x)\le\omega/2<f(z)<\omega$ then
$\lambda_x=1$, $\lambda_z=(\omega-f(z))/f(z)$; by considering whether $f(x)\le \omega -f(z)$, we see that $\frac{\lambda_x}{\max\{f(z),\omega-f(x)\}}\le 1/f(z)$, and $\frac{\lambda_z}{\max\{f(x),\omega-f(z)\}}\le 1/f(z)$, which implies  \eqref{eq:pair-weight-bound}. Finally, suppose $\omega/2<f(x)\le f(z)<\omega$. Then  $\lambda_x=(\omega-f(x))/f(x)$, $\lambda_z=(\omega-f(z))/f(z)$,
and the left-hand side of \eqref{eq:pair-weight-bound} is  $\frac{2\omega -f(x)-f(z)}{f(x)f(z)}$ which is at most $\frac{2}{\omega}\left(\frac{\omega-f(x)}{f(x)}+\frac{\omega-f(z)}{f(z)}\right)$  and  \eqref{eq:pair-weight-bound} holds, since 
\begin{equation*}
\begin{aligned}
 &\frac2\omega\left(\frac{\omega-f(x)}{f(x)}
                  +\frac{\omega-f(z)}{f(z)}\right)
       -\frac{2\omega-f(x)-f(z)}{f(x)f(z)}\\
 &\qquad=\frac{2f(z)(\omega-f(x))+2f(x)(\omega-f(z))
                    -\omega(2\omega-f(x)-f(z))}{\omega f(x)f(z)}\\
 &\qquad=\frac{(2f(x)-\omega)(\omega-f(z))
                    +(2f(z)-\omega)(\omega-f(x))}{\omega f(x)f(z)}\ge0.
\end{aligned}
\end{equation*}

Therefore, by the claim, 
\begin{align*}
 & \quad \sum_{x,z\in L_0}
    \frac{f(x)f(z)\lambda_x}{\max\{f(z),\omega-f(x)\}}\\
 &\le\frac1\omega\sum_{x,z\in L_0}f(x)f(z)
                   (\lambda_x+\lambda_z) \quad \\
&=\frac1\omega\sum_{x,z\in L_0}f(z)f(x)\lambda_x+ \frac1\omega\sum_{x,z\in L_0}f(x)f(z)\lambda_z \\    
 &=\frac{2f(L_0)}\omega\sum_{x\in L_0}f(x)\lambda_x \\
&\le\frac{q\omega-(3q-2c)^2/8}{\omega}\sum_{x\in L_0}f(x)\lambda_x, 
\end{align*}
where the final inequality follows from Lemma~\ref{clm:B-total-deficiency}. 
\end{proof}

We now derive the desired upper bound on $W_0$. 

\begin{lemma}\label{lem:W-upper}
$ W_0\le\omega\left(f(L_0)+\frac{(2c-q)^2}{8}\right)+7q^{23/8}.$
\end{lemma}

\begin{proof}
If $L_0=\varnothing$, then $W_0=0$ and the bound is immediate.
Assume henceforth that $L_0\ne\varnothing$.   Recall that
$0<\omega<q$ by Lemma~\ref{lem:W-lower}. For convenience, let $r=(3q-2c)/4$ and $B=q\omega/2-r^2$.  Since
$q/2\le c\le3q/2$, we have $0\le r\le q/2$.
Substituting the bounds in Lemmas~\ref{clm:shortfall-contribution} and \ref{eq:pair-weight-sum}  into \eqref{eq:capacity-split}, we obtain
\begin{equation*}\label{eq:capacity-one-weight}
 W_0\le
 \sum_{x\in L_0}f(x)\left[(1-\lambda_x)(q-f(x))
                         +\frac{2B}{\omega}\lambda_x\right]
 +7q^{23/8}.
\end{equation*}

We claim that $(1-\lambda_x)(q-f(x))
                         +\frac{2B}{\omega}\lambda_x \le q+\omega-4r+\frac{2r^2}{\omega}$.  
If $f(x)\le\omega/2$ then $\lambda_x=1$ by definition and, hence, 
$(1-\lambda_x)(q-f(x))=0$ and
$(2B/\omega)\lambda_x=2B/\omega$; so
\begin{align*}
 (1-\lambda_x)(q-f(x)) +\frac{2B}{\omega}\lambda_x&=q-2r^2/\omega\\
&=q+\omega-4r+\frac{2r^2}{\omega}-\frac{(\omega-2r)^2}{\omega}\\
&\le q+\omega-4r+\frac{2r^2}{\omega}.   \end{align*}
If  $f(x)\ge\omega$ then $\lambda_x=0$; hence, 
\begin{align*}
    (1-\lambda_x)(q-f(x))+\frac{2B}{\omega}\lambda_x &=q-f(x) \\
    & =q+\omega-4r+\frac{2r^2}{\omega} +q-f(x)- \left(q+\omega-4r+\frac{2r^2}{\omega}\right)\\
    &=q+\omega-4r+\frac{2r^2}{\omega}-\left((f(x)-\omega)+\frac{2(\omega-r)^2}{\omega}\right)\\
    &\le q+\omega-4r+\frac{2r^2}{\omega}.
\end{align*}
Now assume $\omega/2<f(x)<\omega$.  Then $\lambda_x=(\omega-f(x))/f(x)$, so
\begin{equation*}
\begin{aligned}
 \quad (1-\lambda_x)(q-f(x))+\frac{2B}{\omega}\lambda_x&=\frac{(2f(x)-\omega)(q-f(x))}{f(x)}
          +\left(q-\frac{2r^2}{\omega}\right)\frac{\omega-f(x)}{f(x)}\\
 &=q+\omega-4r+\frac{2r^2}{\omega}
                 -\frac{2(f(x)-r)^2}{f(x)}\\
                 &\le q+\omega-4r+\frac{2r^2}{\omega}.
\end{aligned}
\end{equation*}

Hence, by the above claim, $W_0\le \left(q+\omega-4r+\frac{2r^2}{\omega}\right)f(L_0)+7q^{23/8}.$
If $q-4r+2r^2/\omega\le0$, then $W_0\le \omega f(L_0)+ 7q^{23/8}$ and, thus,  the assertion of the lemma holds. 
Now suppose $q-4r+2r^2/\omega>0$. By Lemma~\ref{clm:B-total-deficiency}, we have 
$f(L_0)<q\omega/2-r^2$; hence 
\[\left(q-4r+\frac{2r^2}{\omega}\right)f(L_0)
 \le\left(q-4r+\frac{2r^2}{\omega}\right)
       \left(\frac{q\omega}{2}-r^2\right)
 =\frac{\omega(q-2r)^2}{2}
       -\frac{2r^2(\omega-r)^2}{\omega}
 \le\frac{\omega(q-2r)^2}{2}.\]
Therefore,
\[
 W_0\le\omega\left(f(L_0)+\frac{(q-2r)^2}{2}\right)+7q^{23/8}=\omega\left(f(L_0)+\frac{(2c-q)^2}{8}\right)+7q^{23/8}, 
\]
where the equality follows from $r=(3q-2c)/4$.
\end{proof}

\section{Proof of Theorem~\ref{thm:main}}

In this section, we complete the proof of Theorem~\ref{thm:main}. Let $q$ be a sufficiently large integer and let $G$ be a $C_4$-free graph with $n$ vertices, where $n=q^2-q+1+c$  and $0\le c\le 2q$. Recall the following notations: For each vertex $v\in V(G)$, $f(v)=q-d(v)$ and $s(v)=d(v)-q$; for $A\subseteq V(G)$, $f(A)=\sum_{v\in A}f(v)$ and $s(A)=\sum_{v\in A}s(v)$;   
\[
 L=\{v\in V(G):d(v)\le q-1\}=\{v\in V(G): f(v)>0\},
\] 
\[
 H=\{u\in V(G):d(u)\ge q+1\}=\{v\in V(G):s(u)>0\}.
\]  \\

{\bf Claim 1}. If $0\le c\le q/2-q^{0.9}$ then  $e(G)\le qn/2$. 

\begin{proof} 
 Suppose $e(G)>qn/2$. 
Then $s(H)-f(L) =2e(G)-qn>0$. 
In particular, $H\ne\varnothing$ and $s(H)\ge |H|$.  Set $x=s(H)/|H|$ and $y=s(H)/q^2$.  
By Lemma~\ref{lem:high-high-subcritical},
$q^{1.9}/2<|H|\le s(H)<q^2$, so $1\le x=O(q^{0.1})$ and $0<y<1$.
We now derive a contradiction by finding incompatible upper and lower bounds for
$\sum_{u\in H}w(u)^2$. 

By Lemma~\ref{lem:local-deficiency}, 
$ w(u) \ge (q-1)s(u)-c+s(N(u)\cap H)$ for every $u\in H$.
Hence, it follows from Lemma~\ref{lem:high-high-subcritical} that
\begin{align*}
 \sum_{u\in H}w(u) \ge(q-1)s(H)-c|H|+\frac{|H|s(H)}q-O(q^{5/2})=|H|q\left(x+y-\frac cq\right)-O(q^{5/2}).
\end{align*}
Since $|H|q>q^{2.9}/2$, we have
\[
 \frac{1}{|H|q}\sum_{u\in H}w(u)
 \ge x+y-\frac cq-O(q^{-0.4}).
\]
Since $c\le q/2-q^{0.9}$, $x\ge 1$ and $y>0$, we have  $1/2+q^{-0.1}\le x+y-c/q=O(q^{0.1})$. Thus, $x+y-\frac cq-O(q^{-0.4})>0$ for sufficiently large $q$ and by Cauchy--Schwarz we have 
\begin{align*}
 \frac{1}{|H|q^2}\sum_{u\in H}w(u)^2
 \ge\left(\frac{1}{|H|q}\sum_{u\in H}w(u)\right)^2
 \ge\left(x+y-\frac cq\right)^2-O(q^{-0.3}).
\end{align*}

On the other hand, by Lemma~\ref{lem:weighted-square} and because $f(L)\le s(H)$,
 \[ \sum_{u\in H}w(u)^2
 <s(H)^2+\frac{q^2}{4}s(H)
 =|H|q^2\left(xy+\frac{x}{4}\right).
 \]
Therefore, we have $(x+y-\frac cq)^2-O(q^{-0.3}) <xy+\frac{x}{4}$, which gives
\[
 \left(x-\frac cq\right)^2-\frac{x}{4}
 +y\left(x-\frac{2c}{q}\right)+y^2
 \le O(q^{-0.3}), 
\]
which, together with $y>0$, $x\ge 1$ and $c\le q/2-q^{0.9}$, implies \[
 \left(x-\frac cq\right)^2-\frac{x}{4} < O(q^{-0.3}). 
\] 
However, when $x\ge 1$ and $c\le q/2-q^{0.9}$, the function
$\left(x-c/q\right)^2-x/4$ is a function increasing in $x$ and decreasing in
$c/q$. Therefore, 
\[\left(x-\frac cq\right)^2-\frac{x}{4}\ge 
 \left(1-\left(\frac12-q^{-0.1}\right)\right)^2-\frac14
 =q^{-0.1}+q^{-0.2}\ge q^{-0.1}.
\]
This gives a contradiction for sufficiently large $q$.
\end{proof}

{\bf Claim 2}. If  
$\lfloor q/2-q^{0.9}\rfloor\le c\le\lceil q/2\rceil$ then $e(G)\le qn/2+q^{1.9}/2+O(q)$ for all  large $q$. 

\begin{proof}
By~\eqref{eq:reiman}, for any $C_4$-free graph $F$ of order $m<q^2+q+1$, 
\[
2e(F)
\le \frac{m}{2}\bigl(1+\sqrt{4m-3}\bigr)
<m(q+1),
\]
so  $F$ has a vertex of degree at most $q$.

Thus, every induced subgraph of $G$ has a vertex of degree at most $q$. Let $G_0$ denote the induced subgraph of $G$ obtained by successively deleting $k:=c-\lfloor q/2-q^{0.9}\rfloor$ vertices, each of degree at most $q$ in the current graph.  Then $G_0$ is a $C_4$-free graph with
$n-k=q^2-q+1+\lfloor q/2-q^{0.9}\rfloor$ vertices.  By
Claim 1,
\[
 e(G)\le e(G_0)+qk
 \le \frac{q(n-k)}{2}+qk
 =\frac{qn}{2}+\frac{qk}{2}.
\]
Thus the claim follows since $k\le q^{0.9}+2$.
\end{proof}

{\bf Claim 3}. If $\lceil q/2\rceil\le c\le\lfloor3q/2\rfloor$ and $q$ is sufficiently large, then $e(G)\le 
 \frac{qn}{2}+\frac{(2c-q)^2}{16}+\frac74q^{31/16}$.

\begin{proof}
Suppose 
$\lceil q/2\rceil\le c\le\lfloor3q/2\rfloor$ and
 $e(G)>\frac{qn}{2}+\frac{(2c-q)^2}{16}+\frac74q^{31/16}$.
By Claim 2, we may assume 
$c>\lceil q/2\rceil$. Let $L_0=\{v\in L: f(v)\ge q^{3/4}\}$, $U=V(G)\setminus L_0$, $W_0=\sum_{x\in L_0}f(x)d_H(x)$, and $\omega=q-c+|L_0|+g(U)/q$.  
By Lemmas~\ref{lem:W-lower} and~\ref{lem:W-upper}, we have 
\begin{align*}
 \omega\bigl(2e(G)-qn\bigr)+\omega f(L_0)-\frac72q^{23/8} \le 
 W_0\le\omega\frac{(2c-q)^2}{8}+\omega f(L_0)+7q^{23/8}.
\end{align*}
This gives 
\[
 \omega\left(2e(G)-qn-\frac{(2c-q)^2}{8}\right)
 \le\left(\frac72+7\right)q^{23/8}=\frac{21}{2}q^{23/8}.
\]
Therefore, since 
$\omega>\frac72q^{15/16}$ (by Lemma~\ref{lem:W-lower}) and  $2e(G)-qn-(2c-q)^2/8>\frac72q^{31/16}$ (by assumption), we have
\[
 \frac{21}{2}q^{23/8}
 \ge\omega\left(2e(G)-qn-\frac{(2c-q)^2}{8}\right)
 >\frac72q^{15/16}\cdot\frac72q^{31/16}
 =\frac{49}{4}q^{23/8},
\]
a contradiction.
\end{proof}

Claims 1-3  prove Theorem~\ref{thm:main} bound for
$c\le\lfloor3q/2\rfloor$, since $q^{1.9}/2+O(q)\le 2q^{31/16}$ for large $q$. Now let $3q/2\le c\le2q$. Set $c_0=\lfloor3q/2\rfloor$ and $k=c-c_0$.  As in the proof of Claim 2, we see by~\eqref{eq:reiman} that 
 $$2e(G)
\le \frac{n}{2}\bigl(1+\sqrt{4n-3}\bigr)\le\frac{n}{2}\bigl(1+\sqrt{4(q^2+q+1)-3}\bigr)=n(q+1);$$
so $G$ has a vertex of degree at most $q+1$. Moreover, for every proper induced subgraph $F$ of $G$ on $m=|V(F)|$ vertices, 
$$2e(F)
\le \frac{m}{2}\bigl(1+\sqrt{4m-3}\bigr)\le\frac{m}{2}\bigl(1+\sqrt{4(q^2+q)-3}\bigr)<m(q+1);$$ 
so $F$ has a vertex of degree at most $q$. Hence, 
we can successively delete
$k$ vertices, with the first vertex of degree at most $q+1$ in $G$ and all other vertices of degree at most $q$ in the corresponding graph. 
The resulting graph $G_0$ has
$n-k=q^2-q+1+c_0$ vertices and satisfies
$e(G)\le e(G_0)+qk+1$.
Applying Claim 3 to $G_0$, we obtain
\begin{align*}
 e(G)
 &\le\frac{(n-k)q}{2}+\frac{(2c_0-q)^2}{16}
      +\frac74q^{31/16}+qk+1\\
 &=\frac{nq}{2}+\frac{q(c-q)}2
      +\frac74q^{31/16}+1+\frac{(3q-2c_0)^2}{16}\\
 &\le\frac{nq}{2}+\frac{q(c-q)}2+2q^{31/16},
\end{align*}
for all sufficiently large $q$, since $3q-2c_0\in\{0,1\}$ and hence $1+\frac{(3q-2c_0)^2}{16}\le 17/16$. So the bound is independent of $c$,  proving Theorem~\ref{thm:main} for $3q/2\le c\le 2q$.

\section{A minimum degree refinement}

Let $h(N)$ denote the least integer $d$ such that every $N$-vertex graph of minimum degree at
least $d$ contains a $C_4$.  Erd\H{o}s \cite[Section~2.5]{Er94} asked whether $h(N)$ is eventually
nondecreasing, or at least cannot decrease by an unbounded amount.  It is connected to star--$C_4$ Ramsey numbers as $r(C_4,K_{1,m})=\min\{N\ge4:h(N)\le N-m\}$.
Burr, Erd\H{o}s, Faudree, Rousseau, and Schelp  \cite{BEFRS89} conjectured that these
thresholds have arbitrarily large additive deficits from the
square-root term, of which Erd\H{o}s offered \$100 for a proof
or disproof. We prove the following related result. 

\begin{theorem}\label{thm:min-degree-refinement}
Fix integer $K\ge0$.  For all sufficiently large integer $q$ depending on $K$, let
 $n=q^2-q+1+c$ where $c$ is an integer and $0\le c\le2q$, and let $G$ be an $n$-vertex
$C_4$-free graph with $\delta(G)\ge q-K$.  Then
\[
 e(G)\le\frac{nq}{2}+
 \begin{cases}
  0,&0\le c\le q-q^{3/4},\\[1mm]
  \dfrac{q(c-q)}2+\dfrac12q^{7/4},
     &q-q^{3/4}\le c\le2q.
 \end{cases}
\]
\end{theorem}

\begin{proof}
Let $f(v)=q-d(v)=-s(v)$ for all $v\in V(G)$, let $L=\{v\in V(G): f(v)>0\}$ and $H=\{v\in V(G): s(v)>0\}$, and let $2e(G)-nq=s(H)-f(L)$.  The assertion is immediate when $s(H)-f(L) \le0$; so
assume $f(L)<s(H)$ (and hence $H\ne\varnothing$). 

For every $v\in V(G)$, since $G$ is $C_4$-free, $N(x)\setminus \{v\}$ and $N(y)\setminus \{v\}$ are disjoint for distinct $x,y\in N(v)$. Hence,
\[
 d(v)(\delta(G)-1)
 \le\sum_{u\in N(v)}(d(u)-1)\le n-1.
\]
Since $\delta(G)\ge q-K$ and $n\le q^2+q+1$, we have
$d(v)=q+O_K(1)$ and hence $|s(v)|=O_K(1)$.  Consequently,
using $f(L)<s(H)=O_K(|H|)$, we have
\[ \sum_{v\in V(G)}s(v)^2=\sum_{v\in L}f(v)^2 +\sum_{v\in H}s(v)^2\le O_K(1)\bigl(f(L)+s(H)\bigr)=O_K(|H|).\]
Moreover, since $n/q^2-1=O(1/q)$ and $|H|=O(q^2)$, it follows from  Lemma~\ref{lem:H-incidence} that
\[ \sum_{v\in V(G)}
 \left(d_H(v)-\frac{|H|}{q}\right)^2=O_K(q|H|).
\]
By Cauchy-Schwarz, 
\[\sum_{v\in V(G)}s(v)(d_H(v)-|H|/q)
 \ge -\left(\sum_{v\in V(G)}s(v)^2 \right)^{1/2}   \left( \sum_{v\in V(G)} \left(d_H(v)-\frac{|H|}{q}\right)^2\right)^{1/2} =-O_K(|H|\sqrt q). 
\]
Hence, \[
\sum_{v\in V(G)}s(v)d_H(v)= \frac {|H|\sum_{v\in V(G)}s(v)}{q}+\sum_{v\in V(G)}s(v)(d_H(v)-|H|/q)\ge \frac{|H|(s(H)-f(L))}{q} + O_K(|H|\sqrt{q}) .
\]

Note that  $\sum_{v\in V(G)}s(v)d_H(v)=\sum_{u\in H}s(N(u))$. For every $u\in H$, Lemma~\ref{lem:local-deficiency}, implies 
\[-s(N(u)\cap L)\ge (q-1)s(u)-c+s(N(u)\cap H);\] 
hence, $s(N(u))\le c-(q-1)s(u)$.
Therefore, 
\[
 \frac{|H|(s(H)-f(L))}{q}
 \le(c-q+1)|H|+O_K(|H|\sqrt q),
\]
which gives
\[ e(G)-nq/2=(s(H)-f(L))/2\le q(c-q)/2+O_K(q^{3/2}).\]

Note that for sufficiently large $q$, $O_K(q^{3/2})\le q^{7/4}/2$.  Thus, if $c\le q-q^{3/4}$ then $s(H)-f(L)\le q(c-q)+O_K(q^{3/2})\le 0$, a contradiction. 
For $c\ge q-q^{3/4}$, we obtain 
$e(G)-nq/2\le q(c-q)/2+q^{7/4}/2$ which gives the second bound.
\end{proof}

\section{Concluding remarks}
\label{sec:construction}

The bounds in Theorem~\ref{thm:main} are tight up to
$O(n^{31/32})$, if certain combinatorial designs, known as divisible design graphs with possible selfloops, exist. The following definition from \cite{BDG26} generalizes the loopless divisible design graphs in
\cite{HKM11}.

\begin{definition}[LDDG]\label{def:lddg}
Let $v,t,a$ be positive integers with $v=ta$, and let
$k,\lambda_1,\lambda_2$ be nonnegative integers.
A \emph{divisible design graph with possible selfloops} (LDDG) with
parameters $(v,k,\lambda_1,\lambda_2,t,a)$ is a finite undirected
graph $D$ on $v$ vertices, with no multiple edges and at most one
selfloop at each vertex, together with a partition of
$V(D)$ into $t$ pairwise disjoint sets each of size $a$.  A selfloop
contributes one to its degree, so $d_D(x)=|N_D(x)|$.  Every vertex has
degree $k$ and, for any two distinct vertices $x,y$,
\[
 |N_D(x)\cap N_D(y)|=
 \begin{cases}
  \lambda_1,&x,y\text{ belong to the same class},\\
  \lambda_2,&x,y\text{ belong to different classes}.
 \end{cases}
\]
Singleton classes ($a=1$) are allowed; in that case the condition
on $\lambda_1$ is vacuous.
\end{definition}

The following is Proposition 3.1 in \cite{BDG26}.

\begin{proposition}\label{lem:vertex number}
    For an LDDG with parameters $(v,k,\lambda_1,\lambda_2,t,a)$,  $t\ge 2$, $a\ge 2$ and $\lambda_1\ne \lambda_2$, we have $k(k-1)=(a-1)\lambda_1+(t-1)a\lambda_2$.
\end{proposition}

To estimate the number of selfloops, we need a result from  Godsil and Newman
\cite{GN08}.

 \begin{lemma} \label{lem:rationboud} Let $X$ be a $k$-regular $n$-vertex  graph with loops, and $\tau$  the
least eigenvalue of its adjacency matrix. For any independent set $S$ of
size $s$ containing $s_1$ loops, we have:
\[
 s\le n \frac{-\tau+\sqrt{\tau^2+4s_1\frac{k-\tau}n}}{2(k-\tau)}
\]

\end{lemma}
We now obtain a bound of selfloops in LDDGs that we will use.

\begin{lemma}\label{lem:core-diagonal}
Let $A$ be the adjacency matrix of an LDDG with parameters
$(N,k,0,1,t,a)$, where $k>0$ and $t\ge2$, and let
$\ell=\operatorname{tr}A$ be its number
of selfloops.  Then $N=k(k-1)+a$ and $\ell\le N/{\sqrt k}$.
\end{lemma}

\begin{proof}
If $a\ge2$, then $N=k(k-1)+a$ by Proposition~\ref{lem:vertex number}. If
$a=1$, then any two distinct vertices have exactly one common neighbor;
fixing a vertex $x$ and counting the pairs $(y,z)$ with $y\ne x$ and
$z\in N(x)\cap N(y)$ gives $k(k-1)=N-1$. The loop bound is immediate if
$k=1$ or $\ell=0$, so assume $k>1$ and $\ell>0$. By the definition of an
LDDG, $A^2=kI+J-K$, where $J$ is the all-ones matrix and $K_{xy}=1$ if $x$
and $y$ belong to the same class (including $x=y$) and $K_{xy}=0$ otherwise.
Since $K$ is positive semidefinite, the eigenvalues of $A^2$ on
the orthogonal complement of the all-ones vector are at most $k$. Hence the
least eigenvalue $\theta$ of $A$ satisfies $\theta\ge-\sqrt k$; see also
\cite[Section~3.2 and Remark~3.14]{BDG26}.

Let $S$ be the set of looped vertices.  No two distinct vertices
of $S$ are adjacent, since otherwise they would have two common
neighbors.  Thus $|S|=\ell$,
and Lemma~\ref{lem:rationboud} gives
\[
 \ell\le N\frac{1-\theta}{k-\theta}
 \le N\frac{1+\sqrt k}{k+\sqrt k}
 =\frac{N}{\sqrt k}.
\]
\end{proof}

The LDDGs relevant here have parameters $(q(q-1)+a,q,0,1,t,a)$ or $(q(q+1)+a,q+1,0,1,t,a)$. After their selfloops are removed, they are simple $C_4$-free graphs of minimum degree at
least $q-1$, and hence $h(N)\ge q$, where $h$ is defined in Section~6.
In the remainder of this section, we show that if such LDDGs exist then the bounds in Theorem~\ref{thm:main} are tight up to $O(n^{31/32})$.

\begin{proposition}
\label{cor:sharpness-intro}
Let $q\to\infty$ through positive integers, let $c=c(q)$ be an integer
with $0\le c\le2q$, and set $n=q^2-q+1+c$.
\begin{enumerate}
\item [(1)] If $c\le3q/2$ and there exists an LDDG with parameters
$(q(q-1)+a,q,0,1,t,a)$, where
$a=\min\{c+1,(q+2c+2)/4\}+O(q^{15/16})$ and $0\le1+c-a\le t$, then the upper bounds in Theorem~\ref{thm:main} for $c\le 3q/2$ are attained up to
an additive error $O(n^{31/32})$.
\item [(2)] If $c>3q/2$ and there exists an LDDG with parameters
$(q(q+1)+a,q+1,0,1,t,a)$, where $1\le a=O(q^{15/16})$, then the upper bound in Theorem~\ref{thm:main} for $3q/2<c\le 2q$ is attained up to
an additive error $O(n^{31/32})$.
\end{enumerate}
\end{proposition}

\begin{proof}
First, we consider the range $0\le c\le 3q/2$.
Let $\mathcal D$ be an LDDG with parameters $(N,q,0,1,t,a)$,
classes $V_1,\dots,V_t$, and $\ell$ selfloops. Let $b$ be an integer with $0\le b\le t$. Let $G$ be obtained from ${\cal D}$ by deleting all selfloops and adding, for each $1\le i\le b$, a vertex $v_i$ and edges from $v_i$ to all vertices in $V_i$. Then $G$ is $C_4$-free, $|V(G)|=q^2-q+a+b$ and $e(G)=\frac q2(q^2-q+a)+ab-\frac\ell2$.

To see that $G$ is $C_4$-free, we check that any two distinct vertices of $G$ have at most one common neighbor. This is clear for two vertices of ${\cal D}$ in different classes. Two vertices in the same class $V_i$ have no common neighbor in ${\cal D}$, so $v_i$ is their only possible common neighbor in $G$. The vertices $v_i$ and $v_j$ with $i\ne j$ have none. If $v_i$ and a vertex $x$ of ${\cal D}$ had two common neighbors $y,y'\in V_i$, then $x$ would be a common neighbor of $y$ and $y'$ in ${\cal D}$, contradicting $\lambda_1=0$. By Lemma~\ref{lem:core-diagonal}, $|V(G)|=N+b=q^2-q+a+b$. Since a selfloop contributes one to the degree, ${\cal D}$ has $(qN-\ell)/2$ edges that are not selfloops. Hence, $e(G)=(qN-\ell)/2+ab=\frac q2(q^2-q+a)+ab-\frac\ell2$.

Under the first existence condition in
Proposition~\ref{cor:sharpness-intro}, choose $b=1+c-a\in[0,t]$.
Then $|V(G)|=n$.  Since $a=O(q)$, Lemma~\ref{lem:core-diagonal}
gives $\ell=O(q^{3/2})$, and the edge count can be written as
\begin{align}
 e(G)
 &=\frac{nq}{2}+(c+1-a)\left(a-\frac q2\right)-\frac\ell2\notag\\
 &=\frac{nq}{2}+\frac{(2c-q+2)^2}{16}
   -\left(a-\frac{q+2c+2}{4}\right)^2-\frac\ell2.
 \label{eq:core-optimization}
\end{align}

This identity explains the class-size condition in Proposition~\ref{cor:sharpness-intro}.  Put
\[
 a_*:=\frac{q+2c+2}{4}.
\]
The constraint $b\ge0$ is exactly $a\le c+1$, and the correction in
\eqref{eq:core-optimization}, before the loop loss, is a concave
quadratic in $a$ with maximum at $a_*$.  Thus its optimal value on
$a\le c+1$ is attained at
\[
 a_0:=\min\{c+1,a_*\}.
\]
The hypothesis of the proposition asks for an available class size within
$O(q^{15/16})$ of this optimizer and for enough classes to realize
$b=1+c-a$.

\smallskip
Suppose $0\le c\le q/2$. Here $|a_0-(c+1)|\le1/2$, so the prescribed class size satisfies
$a=c+1+O(q^{15/16})$.
Thus $b=O(q^{15/16})$ and $a-q/2=O(q)$, so
the first line of \eqref{eq:core-optimization} gives
\begin{equation}\label{eq:flat-construction}
 e(G)=\frac{nq}{2}+O(q^{31/16}).
\end{equation}
If an LDDG exists with the exact class size $a=c+1$, then $b=0$ and
no centers are needed.

Now assume $q/2\le c\le 3q/2$.  Now $a_0=a_*$, and hence $a=a_*+O(q^{15/16})$.  The squared deviation in
\eqref{eq:core-optimization} is $O(q^{15/8})$.  Since replacing
$(2c-q+2)^2/16$ by $(2c-q)^2/16$ changes the expression by $O(q)$,
we obtain
\begin{equation}\label{eq:quadratic-construction}
 e(G)=\frac{nq}{2}+\frac{(2c-q)^2}{16}+O(q^{15/8}).
\end{equation}

\smallskip
For the range $3q/2\le c\le 2q$,
let $\mathcal D$ be an LDDG with parameters $(N,q+1,0,1,t,a)$, where
$N=q(q+1)+a$.
Let $\ell$ be the number of selfloops of $\mathcal D$, and let $D$ be
the graph obtained by removing them.  Then $D$ is a simple $C_4$-free
graph of maximum degree at most $q+1$, with
$((q+1)N-\ell)/2$ edges.  Lemma~\ref{lem:core-diagonal} gives
$\ell\le N/\sqrt{q+1}$.

Set $d=N-n=2q+a-1-c$.  Since $a\ge1$ and $c\le2q$, we have $d\ge0$.
Deleting any $d$ vertices removes at most $d(q+1)$ edges, so the
remaining graph has $n$ vertices and
\begin{align*}
 e(G)&\ge\frac{(q+1)N-\ell}{2}-d(q+1)\\
 &=\frac{nq}{2}+\frac{q(c-q)}2
   +c-\frac{3q}{2}+\frac12-\frac{(q+1)(a-1)}2-\frac\ell2\\
 &\ge\frac{nq}{2}+\frac{q(c-q)}2
       -\frac{(q+1)(a-1)}2-\frac{N}{2\sqrt{q+1}},
\end{align*}
where the last line uses $c\ge3q/2$ and the bound on $\ell$.
No geometric realization is used here.  Nevertheless,
if a projective plane of order $q$ admits any polarity, its looped
polarity graph is an LDDG with parameters
\[
 (q^2+q+1,q+1,0,1,q^2+q+1,1).
\]
Thus the above lower bound applies with $a=1$, without
any orthogonality assumption.  Its selfloops correspond exactly to the
absolute points of the polarity, and the Baer--Seib bound
$\ell\le q^{3/2}+1$ \cite{Baer46,Seib70} improves the conclusion to
\[
 e(G)\ge\frac{nq}{2}+\frac{q(c-q)}2-\frac{q^{3/2}+1}{2}.
\]
In general, since $a=O(q^{15/16})$, the lower bound above loses only
$O(qa+q^{3/2})=O(q^{31/16})$.

\smallskip
These lower bounds match Theorem~\ref{thm:main} to the claimed accuracy.
The only apparent mismatch is the transition band
$q/2-q^{0.9}\le c\le q/2$, where the theorem uses the quadratic upper
bound while the displayed limiting profile is flat; there the quadratic
correction is only $O(q^{1.8})$.  This and all other errors, including
the explicit $2q^{31/16}$ in Theorem~\ref{thm:main}, are
$O(q^{31/16})$.  Therefore, under the assumptions of the proposition,
\[
 \ex(n,C_4)=\frac{nq}{2}+O(q^{31/16})+
 \begin{cases}
  0,&0\le c\le q/2,\\[1mm]
  \dfrac{(2c-q)^2}{16},&q/2\le c\le3q/2,\\[2mm]
  \dfrac{cq}{2}-\dfrac{q^2}{2},&3q/2\le c\le2q
 \end{cases}
 .
\]
The adjacent expressions agree at $c=q/2$ and $c=3q/2$.
Since $n\sim q^2$, we have $O(q^{31/16})=O(n^{31/32})$, proving
the proposition.
\end{proof}

Note that for (2),  the looped graph of any polarity of a projective
plane of order $q$ is admissible with $a=1$ and $t=q^2+q+1$, since any two distinct polar lines meet in exactly one point. Further note that the stated numerical conditions
on $a$ and $t$ do not themselves guarantee an LDDG.  On the other hand,
the second item applies to every projective-plane polarity, not only to
orthogonal ones.  In particular, the orthogonal polarity of
$\mathrm{PG}(2,q)$ exists for every prime power $q$ \cite{Br66,ERS};
hence the final range is unconditional when $q$ is a prime power. (A polarity is an incidence-preserving involution
interchanging points and lines.  Its looped polarity graph has the
points as vertices, with $x$ adjacent to $y$ when $x$ lies on the polar
line of $y$; an absolute point therefore carries a selfloop.)

The implied constants depend only on those in the
$O(q^{15/16})$ class-size assumptions and are uniform in $c$.
The conditional sharpness leaves a concrete existence problem.  When $3q/2\le c\le 2q$, one type of LDDGs of degree $q+1$ supply all relevant orders,
whereas when $0\le c\le 3q/2$, the class size must vary with $c$.
It would be interesting to construct infinite families satisfying the
conditions in Proposition~\ref{cor:sharpness-intro}, or to find different
$C_4$-free constructions with the same edge profile.
\section*{Use of AI}

The authors developed the weighted quasirandomness method and found, by hand,
the original proof for the first range of Theorem~\ref{thm:main}. The proof
for the second range, which builds on this method, was obtained using GPT-5.6
(via ChatGPT Edu). GPT-5.6 was also used to improve the proofs
throughout the paper, including that for the first range. Other GPT models and
Claude were used to check the proofs, suggest corrections, and
polish the text. The authors have verified all proofs and take full
responsibility for the paper.

\end{document}